\documentclass[12pt,a4paper]{amsart}
\usepackage[T1]{fontenc}
\usepackage[utf8]{inputenc}
\usepackage{lmodern,microtype}
\usepackage[margin=20mm]{geometry}

\usepackage{amsmath,amssymb,amsthm,mathtools}
\usepackage{enumitem,needspace}
\usepackage[hidelinks]{hyperref}

\newtheorem{theorem}{Theorem}[section]
\newtheorem{lemma}[theorem]{Lemma}
\newtheorem{proposition}[theorem]{Proposition}

\theoremstyle{definition}

\newcommand{\D}{\mathsf{D}}
\newcommand{\Dsm}{\mathsf{D}_{sm}}
\newcommand{\Dbig}{\mathsf{D}_{big}}
\newcommand{\Ksm}{\mathsf{K}_{sm}}
\newcommand{\Kbig}{\mathsf{K}_{big}}

\newcommand{\Mod}{\textnormal{-}\mathrm{Mod}}
\newcommand{\fmod}{\textnormal{-}\mathrm{mod}}
\newcommand{\Hom}{\operatorname{Hom}}
\newcommand{\Ext}{\operatorname{Ext}}
\newcommand{\im}{\operatorname{im}}

\newcommand{\keepstatement}{\interlinepenalty=10000
  \predisplaypenalty=10000
  \postdisplaypenalty=10000
  \interdisplaylinepenalty=10000}
\AddToHook{env/lemma/begin}{\keepstatement}
\AddToHook{env/theorem/begin}{\keepstatement}
\AddToHook{env/proposition/begin}{\keepstatement}
\setlist[enumerate]{label=\textup{(\roman*)},leftmargin=2em}
\title[Unbounded derived categories of small and big modules]{Unbounded derived categories of small and big modules: the natural functor is not always faithful}
\author{Denis Tereshkin}
\date{}

\begin{document}
\postdisplaypenalty=500
\setlength{\abovedisplayshortskip}{2pt plus 2pt}
\setlength{\belowdisplayshortskip}{4pt plus 2pt}
\setlength{\abovedisplayskip}{8pt plus 2pt minus 2pt}
\setlength{\belowdisplayskip}{8pt plus 2pt minus 2pt}
\begin{abstract}
We prove that for a finite-dimensional algebra \(R\) of finite representation type the natural functor from the ``small'' derived category to the ``big'' one is faithful. We also construct an explicit nonzero morphism in the ``small'' derived category of the algebra \(k[x, y]/(x^2, y^2)\) over an infinite field, which vanishes in the ``big'' derived category.
\end{abstract}
\maketitle
\vspace{-1.25em}

\section{Introduction}
In this note we present an answer to the question posed in the paper by L.~Positselski and O.~Schn\"urer in the discussion following \cite[Theorem~3.1]{PS}: is the natural functor from the unbounded derived category of finitely presented modules to the derived category of all modules faithful? The answer is in the title: not always. The explicit example is constructed in Section~\ref{example}, with the proof provided in Lemma~\ref{lemma:vanishing} and Theorem~\ref{nonvanishing}.

\medskip\noindent The author is grateful to ChatGPT Sol for correcting innumerable misprints, assistance in streamlining the proofs, pointing out that the proof of the earlier version of Theorem~\ref{FRTimplies} immediately generalizes from serial algebras to all algebras of finite representation type, and for accidentally reviving the author's interest in the question answered here by pointing out a passage in \cite{CNS}: ``we should not expect \(\bigoplus_i A_i[i]\) to automatically satisfy the universal properties of either product or coproduct in the derived category''. We provide explicit \mbox{examples of this behaviour.}

\medskip\noindent\textit{Notation.} Let \(\D(\mathcal{A})\) denote the unbounded derived category of an abelian category \(\mathcal A\). The full subcategories \(\D^{\geq n}(\mathcal A), \D^{\leq m}(\mathcal A) \subset \D(\mathcal{A})\) consist of objects represented by chain complexes supported in the corresponding degrees (equivalently, with homology supported in the corresponding degrees; t-structure approximations provide strict representatives). By slight suppression of notation, we will treat any object of an abelian category as a complex concentrated in degree \(0\), and as a corresponding object of its derived category. \(-[1]\) denotes the shift of a complex in the direction opposite to the differential, and the corresponding shift functor \mbox{on the derived category.} 

\(R\Mod\) is the category of left modules over \(R\), and \(R\fmod\) is the subcategory of finitely presented modules, which is abelian if \(R\) is left coherent (which holds for all rings considered in the paper). \(\Dbig \vcentcolon= \D(R\Mod)\) and \(\Dsm \vcentcolon= \D(R\fmod)\) denote their derived categories; the assumed ring \(R\) will be clear from the context. \(\Ksm, \Kbig\) denote the homotopy categories of complexes of those abelian categories. \(\Phi \colon \Dsm \to \Dbig\) is the natural functor induced by the inclusion \(R\fmod \subset R\Mod\).

\section{Homological lemmas}\label{homologicbackground}

\begin{lemma}\label{lemma:factorization-existence}
    Let \(\mathcal A\) be an abelian category, and \(f\colon U \to V\) any morphism in \(\D(\mathcal A)\). Suppose that \(U \in \D^{\geq 0}(\mathcal A)\), and \(V \in \D^{\leq 0}(\mathcal A)\). Then there exists a factorization \(f = gh \colon U \xrightarrow{h} D \xrightarrow{g} V\) through an object \(D \in \mathcal A\), considered as an object of \(\D(\mathcal A)\).
\end{lemma}
\begin{proof}
    Represent \(f\) as a left fraction in the category of complexes
    \[
        U \xlongleftarrow[\sim]{l} W \xlongrightarrow{r} V,
    \]
    where \(l\) is a quasi-isomorphism. As \(V\) is concentrated in nonpositive degrees, \(r\) factors through the brutal truncation \(\sigma_{\leq 0} W\). Because \(H^{< 0}(W) = 0\), the map \(\sigma_{\leq 0} W \to \operatorname{coker}(d^{-1}_W) =: D\) is a quasi-isomorphism, giving the required factorization in the derived category.
\end{proof}

\begin{lemma}\label{lemma:factorization-zero-effacement}
    Given \(U \in \D^{\geq 0}(\mathcal A)\), \(D \in \mathcal A\), \(V \in \D^{\leq -1}(\mathcal A)\) and a pair of morphisms
    \[
        U \xrightarrow{f} D \xrightarrow{g} V, \qquad gf = 0,
    \]
    there exists a factorization \(f = ht \colon U \xrightarrow{t} T \xrightarrow{h} D\) through an object \(T \in \mathcal A\), such that \(gh = 0\).
\end{lemma}
\begin{proof}
    Choose a triangle \(Z \xrightarrow{j} D \xrightarrow{g} V \to Z[1]\); \(Z\) is contained in \(\D^{\leq 0}\), because \(H^1(Z) = \operatorname{coker} H^0(g)\). \(f\) factorizes as \(U \xrightarrow{\tilde f} Z \xrightarrow{j} D\) by exactness of \(\Hom(U, -)\). \(\tilde f\colon U \to Z\) satisfies the assumptions of Lemma~\ref{lemma:factorization-existence}, so there is a \(T \in \mathcal A\) and a factorization \(U \to T \to Z\). The composite \(h\colon T \to Z \to D\) satisfies the requirements for the sought \(h\).
\end{proof}

The following lemmas are taken from \cite[Section~3,~item~(c)]{PS}, with the unnecessary assumption that the ring is quasi-Frobenius removed.

\begin{lemma}\label{phi-bijectivity-inj}
    Suppose that over a ring \(S\), injective envelopes of finitely presented modules are finitely presented. Then \(\Phi_{U, V} \colon \Hom_{\Dsm}(U, V) \to \Hom_{\Dbig}(U, V)\) is bijective for bounded~below~\(V\).
\end{lemma}
This assumption is true for some non-Noetherian coherent rings, e.g., self-injective von Neumann regular rings such as infinite products of fields. For some two-sided artinian rings it is false (ones constructed in \cite{RosenbergZelinsky}).
\begin{proof}
    Under this assumption on \(S\), bounded below small complexes have small homotopy injective Cartan--Eilenberg resolutions: termwise injective envelopes are still finitely presented, and their cosyzygies are finitely presented as cokernels of morphisms between finitely~presented~modules. An object in \(S\fmod\) which is injective in \(S\Mod\) is, obviously, injective in \(S\fmod\), so maps-up-to-chain-homotopy (i.e., \(\Hom_{\Ksm}(-, J)\)) into a bounded below complex \(J\) of finitely presented injectives are canonically isomorphic to \(\Hom_{\Dsm}(-, J)\), see \cite[Tag~013G]{Stacks}. The same is true for \(\Kbig, \Dbig\). As the notion of chain homotopy does not depend on the ambient category, the inclusion \(\Ksm \to \Kbig\) is fully faithful, so there is a chain of isomorphisms
    \[
        \Hom_{\Dsm}(U, J) \cong \Hom_{\Ksm}(U, J) \cong \Hom_{\Kbig}(U, J) \cong \Hom_{\Dbig}(U, J).\qedhere
    \]
\end{proof}
For convenience of the reader, we also spell out the dual statement.
\begin{lemma}\label{phi-bijectivity-proj}
    Over a left coherent ring \(S\), \(\Phi_{U, V} \colon \Hom_{\Dsm}(U, V) \to \Hom_{\Dbig}(U, V)\) is bijective for bounded above \(U\).
\end{lemma}
\begin{proof}
    A ring is left coherent if and only if the kernel of a map between finitely presented left modules is finitely presented. The rest of the proof is formally dual to the previous one.
\end{proof}

The assumptions of Lemmas~\ref{phi-bijectivity-inj},~\ref{phi-bijectivity-proj} are clearly satisfied by any finite-dimensional algebra.

Note that the proof of the statement in \cite[Section~3,~item~(d)]{PS} did not use the quasi-Frobenius property either. We will write down the statement in appropriate generality, to use in Section~\ref{finreptype}.

\begin{lemma}\label{pulling-apart}
    Let \(F \colon \mathcal K \to \mathcal L\) be a triangulated functor, and suppose that \(\mathcal K\) is equipped with a \(t\)-structure such that the canonical map
    \[
    \Hom_{\mathcal K}(U, V)
    \longrightarrow
    \Hom_{\mathcal L}(F U,F V)
    \]
    is bijective whenever \(U \in \mathcal K^{\leq n}\), or \(V \in \mathcal K^{\geq m}\) for some \(n, m \in \mathbb Z\).

    Then, for every morphism \(f \colon X \to Y\) belonging to \(\ker F\), and every \(i, j \in \mathbb Z\), there exists a factorization of \(f\):
    \[
        X \xlongrightarrow{} \tau_{\geq j}X \xlongrightarrow{\widehat f} \tau_{\leq i}Y \xlongrightarrow{} Y
    \]
    with \(\widehat f \in \ker F\).
\end{lemma}
\Needspace{7\baselineskip}
\begin{proof}[Proof sketch]
    Consider an approximation triangle
    \[
        \tau_{\leq j-1}X \xrightarrow{l_X}
        X \xrightarrow{r_X}
        \tau_{\geq j}X \xrightarrow{\delta}
        (\tau_{\leq j-1}X)[1].
    \]
    Since \(F(fl_X) = 0\) and \(\tau_{\leq j-1}X\) is bounded above, the faithfulness assumption gives \(fl_X = 0\). Triangle exactness provides a factorization \(f = g'r_X\) for some \(g' \colon \tau_{\geq j}X \to Y\).

    Fullness allows us to choose \(g' \in \ker F\). Namely, since \(F(g')F(r_X) = F(f) = 0\), exactness of the image of the approximation triangle under \(F\) provides a morphism \(u \colon F(\tau_{\leq j-1}X)[1] \to FY\) such that \(F(g') = uF(\delta)\). The domain of \(u\) is the image of a bounded above object, so, by fullness, \(u = F(v)\). Replacing \(g'\) with \(g \vcentcolon= g' - v\delta\), we obtain the needed \(g r_X = f, F(g) = 0\).

    A formally dual argument produces \(\widehat f\) from \(g\), and modifies it to lie in the kernel of \(F\).
\end{proof}

\section{Algebra preliminaries}
Consider a \(4\)-dimensional commutative algebra \(A \vcentcolon= k[x, y]/(x^2, y^2)\). It is a local Frobenius algebra; in particular, injective modules over it coincide with projective ones. For each \(t \in k \setminus \{0\}\), define an element \(\ell_{t} \vcentcolon= x - ty\). Note that \(\ell_{t} \ell_{-t} = 0\), and \(\ell_{t} \ell_{s} = -(s + t)xy \neq 0\) for \(s \neq -t\). We will use the modules
\[
    M_{t} \vcentcolon= A/\ell_{t} A, \qquad S \vcentcolon= A/(x, y)A.
\]

The kernel and cokernel of the multiplication morphism \(- \cdot \ell_t\colon A \to A\) are isomorphic to \(M_t\), and its image is isomorphic to \(M_{-t}\). Consequently, \(M_{t}\) has a two-periodic minimal projective-injective resolution going in either direction; brutal truncations of the acyclic complex
\[
    \dots \xrightarrow{\ell_{t}} A \xrightarrow{\ell_{-t}} A \xrightarrow{\ell_{t}} A \xrightarrow{\ell_{-t}} \cdots
\]
in degrees of appropriate parity provide minimal resolutions of \(M_t\) with \mbox{projective-injective terms}
\[
    P_t \vcentcolon= \cdots \xrightarrow{\ell_{-t}} A \xrightarrow{\ell_{t}} A, \qquad
    J_t \vcentcolon= A \xrightarrow{\ell_{t}} A \xrightarrow{\ell_{-t}} \cdots.
\]

\begin{lemma}\label{ext-computation}
    For the modules \(M_t\), the following isomorphisms hold:
    \[
        \Ext^n(M_{t}, S) \cong \Ext^n(S, M_{t}) \cong k, \qquad n \geq 0;
    \]
    \[
        \Ext^n(M_{t}, M_{s}) = 0, \qquad s \notin \{t, -t\}, \qquad n > 0.
    \]
\end{lemma}
\begin{proof}
    \(\Hom_A(A, S) \cong \Hom_A(S, A) \cong S\), and in the resolutions \(P_t, J_t\) the differentials are multiplications by an element in the maximal ideal, so the complexes \(\Hom_A(P_t^*, S)\) and \(\Hom_A(S, J_t^*)\) have zero differential and all terms isomorphic to \(S\).

    To prove the claim in the second line, observe that multiplication by \(\ell_{s}\) on \(M_{t}\) is a rank \(1\) operator, sending \(1 + \ell_{t}A\) to \((t - s)y + \ell_{t}A\), so \(\Hom_A(P_t^i, M_s)\) is a complex of \(2\)-dimensional vector spaces with differential of rank \(1\), so its homology is zero in positive degrees.
\end{proof}

Let \(D\) be a finite-dimensional \(A\)-module and \(h \colon D \to S\) a morphism.

\begin{lemma}\label{lemma:ext-condition1}
    If for some \(n \geq 0\) \(h_* \colon \Ext^n(M_{t}, D)\longrightarrow\Ext^n(M_{t}, S)\)
is surjective, then there is \(d \in D\) such that
    \[
        \ell_{(-1)^n t}d = 0, \qquad h(d) = 1.
    \]
\end{lemma}
\begin{lemma}\label{lemma:ext-condition2}
    If for some \(m \geq 1\) \(h^* \colon \Ext^m(S, M_t) \longrightarrow \Ext^m(D, M_t)\) is zero, then there exists a morphism \(q \in \Hom_A(D, A)\) such that
    \[
        q(d)\ell_{(-1)^{m-1} t} = h(d)xy \qquad (d \in D).
    \]
\end{lemma}
\begin{proof}[Proof of Lemmas~\ref{lemma:ext-condition1} and~\ref{lemma:ext-condition2}]

    Take \(n \geq 0\), \(m \geq 1\). In \(\Hom_A(P_t, D)\) a degree-\(n\) cocycle is determined by \(d\) with \(\ell_{(-1)^n t} d = 0\). Its image in the complex with zero differential obtained by Homming into \(S\) is \(h(d)\), so we just lift \(1 \in S\).

    In \(\Hom_A(S, J_t)\) the degree-\(m\) generator sends \(1\) to \(xy\). Its pullback is a boundary precisely when the map \(d \mapsto h(d)xy\) equals \(\ell_{(-1)^{m-1} t} q\) for some \(q \colon D \to A\).
\end{proof}

\section{Construction of a morphism}\label{example}

Let the base field \(k\) be infinite. Choose two sequences \((a_n)_n, (b_m)_m\) of nonzero elements of \(k\) with pairwise distinct images \(\pm a_n, \pm b_m\) in \(k^{\times}/\{\pm 1\}\).

Choose nonzero elements
\[
    \zeta_n \in \Ext^n(M_{a_n}, S), \qquad \eta_m \in \Ext^m(S, M_{b_m}),
\]
which we consider as morphisms in either \(\Dsm\) or \(\Dbig\), identified via \(\Phi\). There are morphisms
\[
    \tilde \zeta_n \colon P^*_{a_n}[-n] \to S, \qquad \tilde \eta_m \colon S \to J^*_{b_m}[m]
\]
in the category of complexes, representing extension classes \(\zeta_n, \eta_m\). In the category of complexes of all (not necessarily finitely presented) modules, products and coproducts are degree-wise, so there are corresponding morphisms
\[
    \tilde \zeta\colon \bigoplus_n P_{a_n}[-n] \to S, \qquad \tilde \eta\colon S \to \prod_m J_{b_m}[m].
\]

The localization functor \(\mathsf{Loc}_{\mathcal{A}}\) from the category of complexes to the derived category preserves (co)products if the abelian category \(\mathcal A\) has exact (co)products (\cite[Prop.~3.5.1]{KrauseLoc}, for example). Consider the objects
\[
    X \vcentcolon= \mathsf{Loc}_{A\fmod} \left( \bigoplus_{n \ge 1} M_{a_n}[-n] \right),
    \qquad
    Y \vcentcolon= \mathsf{Loc}_{A\fmod} \left( \prod_{m \ge 1} M_{b_m}[m] \right)
\]
in \(\Dsm\). The objects \(\Phi(X), \Phi(Y)\) indeed represent the coproduct and product of shifted copies of \(M\)'s in \(\Dbig\). By the universal property of the (co)product, we have (up to transporting along a quasi-isomorphism) the following equalities in \(\Dbig\):
\[
    \tag{\(\ast\)}\label{eq:coprod} \mathsf{Loc}_{A\Mod}(\tilde \zeta) \iota_n = \zeta_n, \qquad \pi_m \mathsf{Loc}_{A\Mod}(\tilde \eta) = \eta_m,
\]
where \(\iota_n\colon M_{a_n}[-n] \to X, \pi_m\colon Y \to M_{b_m}[m]\) are (co)product (co)projections in \(\Dbig\). By Lemmas~\ref{phi-bijectivity-inj},~\ref{phi-bijectivity-proj} the map \(\Phi\colon \Hom_{\D(A\fmod)}(U, V) \to \Hom_{\D(A\Mod)}(U, V)\) is an isomorphism if either the domain is bounded above, or the codomain is bounded below. Therefore, there are morphisms \(\zeta: X \to S, \eta: S \to Y\) in \(\Dsm\), uniquely determined by equalities
\[
    \Phi(\eta) = \mathsf{Loc}_{A\Mod}(\tilde \eta), \qquad \Phi(\zeta) = \mathsf{Loc}_{A\Mod}(\tilde \zeta).
\]

\section{Explicit example}
\begin{lemma}\label{lemma:vanishing}
    The composition \(\Phi(\eta \zeta)\colon X \longrightarrow Y\) is zero in \(\Dbig\).
\end{lemma}
\begin{proof}
    By the universal properties in \(\Dbig\) and Lemma~\ref{ext-computation},
    \[
        \Hom_{\Dbig}(X, Y) \cong \prod_{n \geq 1} \prod_{m \geq 1} \Ext^{n+m}_A(M_{a_n}, M_{b_m}) = 0.\qedhere
    \]
\end{proof}

\begin{theorem}\label{nonvanishing}
    The composition \(\eta \zeta\) is nonzero in \(\Dsm\).
\end{theorem}
\begin{proof}
    Suppose otherwise. By Lemma~\ref{lemma:factorization-zero-effacement}, there is a finite-dimensional module \(D\) and a~\hbox{factorization}
    \[
        X \xrightarrow{c} D \xrightarrow{h} S, \qquad hc = \zeta, \qquad \eta h = 0.
    \]
    For each \(n\), precomposing the first equality with \(\iota_n\) implies that \(\zeta_n\) is in the image of
    \[
        h_* \colon \Ext^n_A (M_{a_n}, D) \to \Ext^n_A (M_{a_n}, S).
    \]
    Lemma~\ref{lemma:ext-condition1} implies that there is a sequence of elements \(d_n \in D\) such that
    \[
         h(d_n) = 1, \qquad \ell_{c_n}d_n = 0; \qquad c_n \vcentcolon= (-1)^{n} a_n.
    \]

    \Needspace{6\baselineskip}
    On the other hand, \(\pi_m \eta h = \eta_m h = 0\); hence \(h^* \eta_m = 0\). Applying Lemma~\ref{lemma:ext-condition2} produces a map \(w\colon D \to A\), \(w(d) = h(d)xy\), which lies in the image of
    \[
        T_{\lambda}: \Hom_A(D, A) \to \Hom_A(D, A), \qquad T_{\lambda}(f)(d) = f(d)\ell_{\lambda},
    \]
    for all \(\lambda\) which are equal to \((-1)^{m - 1} b_m\).

    Thus, there is a pencil \(T_{\lambda}\) of linear maps on a finite-dimensional vector space, and \(w\) lies in the image for infinitely many \(\lambda\). For any pencil of linear maps, the set of parameters for which the image contains a fixed vector in the codomain is Zariski constructible. An infinite constructible subset of the affine line is open (equivalently, cofinite), so it contains all but finitely many \(\lambda\). Choose one of the \(c_n\) which is not contained in this finite set; it produces a map \(q \in \Hom_A(D, A)\) such that \(q(d)\ell_{c_n} = h(d)xy\). \(\ell_{c_n} q(d_n) = q(\ell_{c_n} d_n) = 0\), but then we obtain a contradiction
    \[
        0 = q(d_n)\ell_{c_n} = h(d_n)xy = xy.\qedhere
    \]
\end{proof}

\section{Faithfulness for algebras of finite representation type}\label{finreptype}

The proof of Theorem~\ref{FRTimplies} was obtained, more or less, by reverse-engineering the proof of \mbox{\cite[Proposition~2.1]{PS}}, and modifying it by replacing an arbitrary factorization by a \mbox{direct summand projection.}

The first version of the theorem had a much longer proof and relied on a technical assumption of ``termwise finite representation type for \(\Dsm\)'', satisfied, for example, by Nakayama algebras. The author is glad to have a shorter and more general proof, only assuming a commonly used and easily verified property.

A finite-dimensional algebra \(R\) has \emph{finite representation type} if, up to isomorphism, there are only finitely many indecomposable finitely presented left \(R\)-modules~\(N_i\). This condition is left-right symmetric, by the contravariant equivalence between left and right finitely~presented~modules.

For such an algebra, every module is a direct sum of copies of \(N_i\); for a proof of this fact, see~\mbox{\cite[Corollary~4.4]{RTQF3}}. The converse statement is also true: if every module over a finite-dimensional algebra is a direct sum of finitely presented modules, then it has finite representation~type,~see~\cite{AuslanderLarge}.

By Lemmas~\ref{phi-bijectivity-inj}--\ref{pulling-apart}, it suffices to prove the following statement.

\begin{theorem}\label{FRTimplies}
    Let \(R\) be a finite-dimensional algebra of finite representation type. Then for any morphism \(e \colon X \to Y\) with \(X \in \Dsm^{\geq 1}, Y \in \Dsm^{\leq -1}\), such that \(\Phi(e) = 0\), we have \(e = 0\).
\end{theorem}
\begin{proof}
    The setup provides by Lemma~\ref{lemma:factorization-existence} applied in \(\Dsm\) a factorization
    \[
        e = ba \colon X \xrightarrow{a} M \xrightarrow{b} Y
    \]
    of \(e\) through a finitely presented module \(M\), and by Lemma~\ref{lemma:factorization-zero-effacement} applied in \(\Dbig\) a factorization
    \[
        \Phi(a) = ht \colon \Phi X \xrightarrow{t} T \xrightarrow{h} M
    \]
    of \(\Phi(a)\) through a (possibly infinitely generated) module \(T\), with \(\Phi(b)h = 0\).

    Let \(K\) be the kernel of \(h\). As \(M\) is finite-dimensional, we can choose a basis of \(\im h\), lift it and pick a finitely presented submodule \(L = Rx_1 + \dots + Rx_k \subset T\) mapping surjectively onto \(\im h\), so \(T = L + K\).

    Pick a direct sum decomposition of \(K\) into finitely presented modules \(K \cong \bigoplus_{i \in I} K_i\). The submodule \(L \cap K \subset K\) is finitely presented, so its image lies in a \emph{finite} subsum \(\bigoplus_{j \in J} K_j =\vcentcolon K^0\). Denote the complementary subsum as \(K^1 \vcentcolon= \bigoplus_{i \in I \setminus J} K_i\). But then it follows that
    \[
        T \cong (L + K^0) \oplus K^1.
    \]
    Indeed, they generate \(T\), and if \(x \in (L + K^0) \cap K^1\), for any representation \(x = l + k, l \in L, k \in K^0\) we have by definition \(l \in L \cap K \subset K^0\), so \(x = 0\) by the directness of \(K = K^0 \oplus K^1\). Denote the direct summand \(L + K^0\) as \(T_0\). There is a canonical projection \(\pi_0 \colon T \to T_0\), and a restriction \(h_0 \colon T_0 \to M\) of \(h\). The module \(T_0\) is, obviously, finitely presented.

    \Needspace{7\baselineskip}
    We have the following equalities:
    \[
        \Phi(a) = h_0 \pi_0 t, \qquad \Phi(b) h_0 = 0.
    \]
    Lift \(\pi_0 t \colon \Phi(X) \to T_0\) to a map \(\tilde t\colon X \to T_0\) in \(\Dsm\) via the inverse of the isomorphism \(\Phi_{X, T_0}\). Observe that two maps \(h_0 \tilde t, a \in \Hom_{\Dsm}(X, M)\) become equal in \(\Dbig\):
    \[
        \Phi(h_0 \tilde t) = \Phi(h_0) \Phi(\tilde t) = \Phi(h_0) \pi_0 t = ht = \Phi(a).
    \]
    Their codomain is bounded below, so \(h_0 \tilde t = a\) in \(\Dsm\). Since \(\Phi(b h_0) = 0\), and \(T_0\) is bounded, we get that \(b h_0 = 0\) in \(\Dsm\).

    Combining all these equalities, we get
    \[
        e = ba = b (h_0 \tilde t) = (b h_0) \tilde t = 0,
    \]
    therefore, \(\Phi\) is faithful.
\end{proof}

\Needspace{16\baselineskip}
\section{Further research}

In the subsequent paper we hope to present a proof of the following statement (which seems to be true; there is a text claiming to prove it, written by ChatGPT and based on the author's drafts; however, the current state of said text is below the standards of responsible~\mbox{mathematical communication).}
\begin{proposition}
    For a quasi-Frobenius finite-dimensional algebra \(A\), \newline the following are equivalent:
    \begin{enumerate}[midpenalty=10000,topsep=4pt,itemsep=2pt]
        \item \(A\) has finite representation type.
        \item The big stable module category of \(A\Mod\) is phantomless.
        \item \(\Phi\) is faithful for \(A\).
    \end{enumerate}
\end{proposition}
The equivalence (i) \(\Leftrightarrow\) (ii) is relatively well-known (see \cite[Proposition~6.15]{BeligiannisPhantom}). It would be very interesting to obtain a direct proof of (ii) \(\Leftrightarrow\) (iii) without using explicit finite-dimensional methods (like Serre duality and Auslander--Reiten quivers).

We want to point out that in general (iii) \(\nRightarrow\) (i), as witnessed by a 7-dimensional algebra \(K_{\epsilon}\) obtained from a Kronecker quiver \(x_1 \rightrightarrows x_2\) by freely adjoining a square-zero endomorphism \(\epsilon\) of \(x_2\). It has infinite global dimension and infinite representation type; however, \(\Phi_{K_{\epsilon}}\) is faithful. (This follows from faithfulness of \(\Phi\) over dual numbers by a direct, but somewhat tedious argument.) So, self-injectivity seems to be necessary; however, the overall behaviour of \(\Phi\) still seems quite mysterious, especially over general rings and non-module categories.

\end{document}